\documentclass[11pt,reqno]{amsart}

\usepackage{geometry}
\usepackage{float}

\usepackage{graphicx} 
\usepackage{amsmath,amstext,amssymb,bm}
\usepackage{leftidx}
\usepackage{algorithm}

\usepackage{soul} 
\usepackage{tikz}
\usetikzlibrary{shapes,arrows}
\usepackage{mathrsfs}
\usepackage{epstopdf}
\usepackage{subcaption}

\usepackage{multirow}
\usepackage{tabularx}
\usepackage[shortlabels]{enumitem}

\usepackage{xcolor}

\usepackage{hyperref}
\usepackage{cleveref}
\hypersetup{
	colorlinks   = true,     
	urlcolor     = blue,     
	linkcolor    = red,      
	citecolor    = red,      
	breaklinks   = true,     
	pdfborder    = {0 0 0}   
}

\numberwithin{equation}{section}
\newtheorem{definition}{Definition}[section]

\newtheorem{remark}{Remark}[section]
\newtheorem{theorem}{Theorem}[section]

\newtheorem{lemma}{{Lemma}}[section]

\allowdisplaybreaks[4]

\begin{document}
	
	\title{An efficient two-grid mixed finite element method for the Swift--Hohenberg equation}

	\author{
		Quan Bui$^1$ and 
		Liet Vo$^2$ 
	}

	\thanks{$^1$  School of Mathematical and Statistical Sciences, The University of Texas Rio Grande Valley, Edinburg, TX 78539, U.S.A. ({\tt }). This author was partially supported by the NSF grant DMS-2530211.}
	
	\thanks{$^2$ School of Mathematical and Statistical Sciences, The University of Texas Rio Grande Valley, Edinburg, TX 78539, U.S.A.  ({\tt liet.vo@utrgv.edu}). This author was partially supported by the NSF grant DMS-2530211. Corresponding authors: Quan Bui and Liet Vo}

	\begin{abstract}
		This paper is concerned with the stability and error estimates
		of a two-grid mixed finite element method for the
		Swift--Hohenberg equation. The proposed method combines the
		Crank--Nicolson time discretization with a two-grid finite
		element approximation, in which the nonlinear problem is
		solved on a coarse grid followed by a linearized problem
		on a fine grid. A new stability estimate is established
		for the coarse-grid approximation, and optimal error estimates
		of order $O(h^{q+1}+H^{2(q+1)}+\tau^2)$ are derived for the
		fine-grid approximation. Numerical experiments are also
		provided to validate the theoretical results and demonstrate
		the computational efficiency of the proposed method.
		The numerical results show that the two-grid method
		achieves the same convergence order as the standard
		fully implicit mixed finite element method while
		significantly reducing the CPU time, with a speedup
		of approximately $21.5$ on the finest mesh.
	\end{abstract}

	\pagestyle{plain}
	
	\maketitle

	
	\medskip
	

	\section{Introduction}
	
	In this paper, we consider the following time-dependent Swift--Hohenberg (SH) equation:
	\begin{subequations}\label{eq:SH}
		\begin{align}
			\partial_t u+\Delta^2u+2\Delta u+f(u)&=0
			&&\text{in }\Omega\times(0,T],\\
			u(x,0)&=u_0(x)
			&&\text{in }\Omega,
		\end{align}
	\end{subequations}
	where $\Omega=(0,L_1)\times(0,L_2)\subset\mathbb{R}^2$ is a rectangular domain with $L_1,L_2>0$, $T>0$ is the final time, and $u_0$ is a given initial function. Here, $u$ denotes the unknown scalar field, and the nonlinear function $f$ is given by $f(u)=u^3+(1-\epsilon)u$, where $\epsilon\in(0,1)$ is a given parameter. Throughout this paper, we impose periodic boundary conditions in both spatial directions. More precisely,
	\[
	u(x_1+L_1,x_2,t)=u(x_1,x_2,t),\qquad
	u(x_1,x_2+L_2,t)=u(x_1,x_2,t),
	\]
	for all $(x_1,x_2)\in\mathbb{R}^2$ and $t\in[0,T]$. The corresponding spatial derivatives of $u$ are also assumed to satisfy the same periodicity conditions.
	
	The SH equation was originally introduced by Swift and Hohenberg
	\cite{swift1977hydrodynamic} to model hydrodynamic fluctuations near the onset
	of Rayleigh--Bénard convection. It has been widely used to study
	pattern formation in various physical systems
	(cf. \cite{cross1993pattern,hohenberg1992effects,hutt2008additive,rosa2000gradient}).
	The SH equation is also closely related to the phase-field crystal
	model, which has applications in crystal growth, dislocation
	dynamics, and deformation of crystalline materials
	(cf. \cite{stefanovic2009phase,wu2010phase}).
	
	Numerical analysis of the SH equation has received considerable
	attention in recent years. Various numerical methods, including
	finite difference, Fourier spectral, and finite element methods,
	have been developed and analyzed
	(cf. \cite{gomez2012new,lee2017semi,lee2019energy,zhang2016large,lee2020new}).
	In \cite{qi2021second}, a second-order energy-stable BDF2 mixed finite
	element method was proposed and analyzed. More recently, Qi
	\cite{qi2024numerical} developed a Crank--Nicolson mixed finite element
	method and established its unconditional energy stability and
	optimal error estimates of order $O(h^{q+1}+\tau^2)$ for $q \in \mathbb{N}$.
	However, the fully implicit schemes require solving nonlinear
	systems at each time step, which becomes computationally
	expensive when the spatial mesh is refined.
	
	To reduce the computational cost of nonlinear finite element
	methods, Xu \cite{xu1994novel,xu1996two} originally introduced the
	two-grid finite element method, which solves a nonlinear problem
	on a coarse grid followed by a linearized problem on a fine grid.
	The method was further studied for semilinear parabolic equations
	in \cite{marion1995error}. More recently, two-grid finite element
	methods have been developed for various nonlinear evolution
	equations (cf. \cite{yi2023two,wang2024two,zhang2025two}).
	These methods provide an efficient alternative to the standard
	nonlinear finite element approximations.

	The goal of this paper is to develop and analyze an efficient
	two-grid mixed finite element method for the SH equation.
	The proposed method combines the Crank--Nicolson time discretization
	with a two-grid finite element approximation. The nonlinear
	problem is solved only on the coarse grid, while a linearized
	problem is solved on the fine grid, which significantly reduces
	the computational cost of the standard fully implicit finite
	element method. We first derive a stability estimate for the
	coarse-grid approximation and then establish the optimal error
	estimate
	\begin{align*}
		\max_{0\leq n\leq N}\|u(t_n)-u_h^n\|
		\leq C\left(h^{q+1}+H^{2(q+1)}+\tau^2\right).
	\end{align*}
	In particular, the proposed method achieves the same optimal
	convergence order as the standard fully implicit mixed finite
	element method under a suitable relation between $h$ and $H$.
	Numerical experiments are also provided to validate the
	theoretical results and examine the computational efficiency
	of the proposed method. The numerical results show that the
	two-grid method significantly reduces the CPU time while
	maintaining comparable accuracy to the standard Newton finite
	element method. In particular, the computational advantage
	becomes more significant as the mesh is refined. On the finest
	mesh considered in our experiments, the two-grid method
	reduces the CPU time by approximately $95.3\%$, corresponding
	to a speedup of $21.5$ compared with the standard Newton
	finite element method. These results indicate that the
	proposed two-grid method is particularly efficient for
	large-scale spatial discretizations of the SH equation.

	The remainder of this paper is organized as follows. In
	Section \ref{sec-2}, we introduce notations and preliminaries, including
	the variational formulation of the SH equation. In Section \ref{sec:3},
	we formulate the two-grid mixed finite element method and
	derive the stability estimates. In Section \ref{sec:4}, we establish
	the error estimates for the proposed method. Finally,
	numerical experiments are presented in Section \ref{sec:numerical} to verify
	the theoretical results and demonstrate the computational
	efficiency of the method.

	
	\section{Preliminaries}\label{sec-2}

	\subsection{Notation}
	
	Standard function space notation will be adopted throughout this paper. Let $W^{s,p}(\Omega)$ denote the standard Sobolev space equipped with the norm $\|\cdot\|_{s,p}$ and seminorm $|\cdot|_{s,p}$. We denote by $L^p_{\mathrm{per}}(\Omega)$ and $W^{s,p}_{\mathrm{per}}(\Omega)$ the corresponding periodic Lebesgue and Sobolev spaces, respectively, and write $H^s_{\mathrm{per}}(\Omega):=W^{s,2}_{\mathrm{per}}(\Omega)$. For $s\geq0$, we denote by $H^{-s}_{\mathrm{per}}(\Omega)$ the dual space of $H^s_{\mathrm{per}}(\Omega)$, with $L^2_{\mathrm{per}}(\Omega)$ as the pivot space. In particular, $\|\cdot\|$ and $\|\cdot\|_\infty$ denote the standard norms in $L^2_{\mathrm{per}}(\Omega)$ and $L^\infty_{\mathrm{per}}(\Omega)$, respectively, and $(\cdot,\cdot)$ denotes the $L^2_{\mathrm{per}}(\Omega)$ inner product. We note that the periodic function spaces considered here do not require the functions to have vanishing spatial mean.
	
	Let $V$ be a Banach space with norm $\|\cdot\|_V$. We define the Bochner space
	\[
	L^2(0,T;V):=\left\{v:(0,T)\to V:\int_0^T\|v(t)\|_V^2\,dt<\infty\right\},
	\]
	equipped with the norm $\|v\|_{L^2(0,T;V)}:=\left(\int_0^T\|v(t)\|_V^2\,dt\right)^{1/2}$. For any nonnegative integer $m$, we also define
	\[
	H^m(0,T;V):=\left\{v\in L^2(0,T;V):\partial_t^l v\in L^2(0,T;V),\ 1\leq l\leq m\right\},
	\]
	where $\partial_t^l v$ denotes the $l$th-order distributional derivative of $v$ with respect to time. The associated norm is given by
	\[
	\|v\|_{H^m(0,T;V)}^2:=\sum_{l=0}^m\int_0^T\|\partial_t^l v(t)\|_V^2\,dt.
	\]
	Moreover, $C([0,T];V)$ denotes the space of continuous $V$-valued functions on $[0,T]$, equipped with the norm $\|v\|_{C([0,T];V)}:=\sup_{t\in[0,T]}\|v(t)\|_V$.
	
	Throughout this paper, we use $C$ to denote a generic positive constant which may depend on $\Omega$, $T$, $\epsilon$, and the initial data $u_0$, but is independent of the mesh sizes $h$, $H$, and the time step $\tau$, unless otherwise stated.

	\subsection{Variational formulations}
	
	In this subsection, we recall the variational formulation and well-posedness of the SH equation \eqref{eq:SH}. We then introduce its mixed formulation, which will be used to construct and analyze our numerical methods.
	
	We first give the definition of a weak solution of \eqref{eq:SH}.

	\begin{definition}\label{def:SH-weak}
		Let $u_0\in H^2_{\mathrm{per}}(\Omega)$. A function $u$ is called
		a weak solution of \eqref{eq:SH} if
		$u\in L^2(0,T;H^2_{\mathrm{per}}(\Omega))$,
		$\partial_t u\in L^2(0,T;H^{-2}_{\mathrm{per}}(\Omega))$,
		and satisfies
		\begin{equation}\label{eq:weak}
			\langle\partial_t u,\chi\rangle
			+(\Delta u,\Delta\chi)-2(\nabla u,\nabla\chi)
			+(f(u),\chi)=0
		\end{equation}
		for all $\chi\in H^2_{\mathrm{per}}(\Omega)$ and almost every
		$t\in(0,T)$, with $u(0)=u_0$ in $L^2_{\mathrm{per}}(\Omega)$.
		Here, $\langle\cdot,\cdot\rangle$ denotes the duality pairing
		between $H^{-2}_{\mathrm{per}}(\Omega)$ and
		$H^2_{\mathrm{per}}(\Omega)$.
	\end{definition}

	The following theorem recalls the existence, uniqueness, and regularity of the weak solution of \eqref{eq:SH}; see \cite[Subsection 2.2]{qi2024numerical}.

	\begin{theorem}\label{thm:SH-wellposed}
		Let $u_0\in H^2_{\mathrm{per}}(\Omega)$. Then problem
		\eqref{eq:SH} admits a unique weak solution $u$ satisfying
		\[
		u\in L^\infty(0,T;H^2_{\mathrm{per}}(\Omega))
		\cap L^2(0,T;H^4_{\mathrm{per}}(\Omega)),
		\qquad
		\partial_t u\in L^2(0,T;L^2_{\mathrm{per}}(\Omega)).
		\]
	\end{theorem}

	To derive a mixed formulation of \eqref{eq:SH}, we introduce the auxiliary variable $\omega=-\Delta u$. Then problem \eqref{eq:SH} can be rewritten as
	\begin{equation}\label{eq:mixed-system}
		\begin{cases}
			\partial_t u-\Delta\omega+2\Delta u+f(u)=0, & \text{in }\Omega\times(0,T],\\
			\omega+\Delta u=0, & \text{in }\Omega\times(0,T],\\
			u(x,0)=u_0(x), & \text{in }\Omega,
		\end{cases}
	\end{equation}
	where both $u$ and $\omega$ satisfy periodic boundary conditions.
	
	We now define the weak solution of the mixed problem \eqref{eq:mixed-system}.
	
	\begin{definition}\label{def:mixed-weak}
		Let $u_0\in H^2_{\mathrm{per}}(\Omega)$. A pair $(u,\omega)$ is called a weak solution of \eqref{eq:mixed-system} if $u\in L^\infty(0,T;H^1_{\mathrm{per}}(\Omega))$, $\omega\in L^2(0,T;H^1_{\mathrm{per}}(\Omega))$, $\partial_t u\in L^2(0,T;H^{-1}_{\mathrm{per}}(\Omega))$, and satisfies
		\begin{align}
			\langle\partial_t u,\chi\rangle+(\nabla\omega,\nabla\chi)-2(\nabla u,\nabla\chi)+(f(u),\chi)&=0,\label{eq:weak-mixed1}\\
			(\nabla u,\nabla v)-(\omega,v)&=0,\label{eq:weak-mixed2}
		\end{align}
		for all $(\chi,v)\in H^1_{\mathrm{per}}(\Omega)\times H^1_{\mathrm{per}}(\Omega)$ and almost every $t\in(0,T)$, with the initial condition $u(0)=u_0$ in $L^2_{\mathrm{per}}(\Omega)$. Here, $\langle\cdot,\cdot\rangle$ denotes the duality pairing between $H^{-1}_{\mathrm{per}}(\Omega)$ and $H^1_{\mathrm{per}}(\Omega)$.
	\end{definition}
	
	The following lemma recalls the well-posedness and regularity of the mixed variational problem; see \cite[Subsection 3.1]{qi2024numerical}.
	
	\begin{lemma}\label{lem:mixed-regularity}
		Let $u_0\in H^2_{\mathrm{per}}(\Omega)$. Then the mixed variational problem \eqref{eq:weak-mixed1}--\eqref{eq:weak-mixed2} admits a unique weak solution $(u,\omega)$ satisfying
		\[
		u\in L^\infty(0,T;H^2_{\mathrm{per}}(\Omega))\cap L^2(0,T;H^4_{\mathrm{per}}(\Omega)),
		\]
		\[
		\partial_t u\in L^2(0,T;L^2_{\mathrm{per}}(\Omega)),\qquad \omega\in L^2(0,T;H^2_{\mathrm{per}}(\Omega)).
		\]
		Moreover, $\omega=-\Delta u$ holds in the distributional sense.
	\end{lemma}
	
	Finally, corresponding to the mixed formulation of the SH equation, we define the energy functional
	
	\begin{align}\label{energyFunctional}
		E(u,\omega)=\frac12\|\omega\|^2-\|\nabla u\|^2+\frac14\|u\|_{L^4}^4+\frac{1-\epsilon}{2}\|u\|^2.
	\end{align}

	This energy functional will be used in the stability analysis of the proposed numerical methods.

	\section{Two-grid mixed finite element method for the SH equation}\label{sec:3}
	\subsection{Formulation of the two-grid mixed finite element method}
	
	In this subsection, we introduce a two-grid mixed finite element method for the SH equation, which provides an efficient solver for the fully implicit finite element scheme. The main idea is to solve the nonlinear problem on a coarse grid and then solve a linearized problem on a fine grid to reduce the computational cost.
	
	Let $\mathcal{T}_H$ and $\mathcal{T}_h$ be two quasi-uniform triangulations of $\Omega$ with mesh sizes $H$ and $h$, respectively, where $0<h<H$ and $\mathcal{T}_h$ is a refinement of $\mathcal{T}_H$. For $\delta\in\{H,h\}$, we define the finite element space
	\[
	S_\delta:=\{v_\delta\in H^1_{\mathrm{per}}(\Omega):v_\delta|_K\in P_q(K),\ \forall K\in\mathcal{T}_\delta\},
	\]
	where $P_q(K)$ denotes the space of polynomials of degree at most $q$ on $K$ for an integer $q\geq1$. Clearly, $S_H\subset S_h\subset H^1_{\mathrm{per}}(\Omega)$.
	
	We next introduce the Ritz projection $R_\delta:H^1_{\mathrm{per}}(\Omega)\to S_\delta$, which is defined by
	\begin{equation}\label{eq:Ritz}
		(\nabla(R_\delta\phi-\phi),\nabla\chi_\delta)=0,\qquad \forall\chi_\delta\in S_\delta,
	\end{equation}
	together with the mean-value condition $(R_\delta\phi,1)=(\phi,1)$. This condition ensures the uniqueness of the Ritz projection under periodic boundary conditions.
	
	Next, we recall the following estimates for the Ritz projection \cite{brenner2008mathematical}:
	
	\begin{lemma}\label{lem:Ritz-error}
		Let $\mathcal{T}_\delta$ be a quasi-uniform, shape-regular triangulation of $\Omega$, where $\delta\in\{H,h\}$. Suppose that $0\leq s\leq q$ and $1<p<\infty$. Then there exists a constant $C>0$, independent of $\delta$, such that
		\begin{equation}\label{eq:Ritz-error}
			\|v-R_\delta v\|_{L^p}+\delta\|v-R_\delta v\|_{W^{1,p}}\leq C\delta^{s+1}\|v\|_{W^{s+1,p}},\qquad \forall v\in W^{s+1,p}_{\mathrm{per}}(\Omega),
		\end{equation}
		provided the corresponding elliptic regularity assumptions hold.
	\end{lemma}
	
	We also define the discrete Laplace operator $\Delta_\delta:S_\delta\to S_\delta$ by
	\begin{equation}\label{eq:Delta-discrete}
		(\Delta_\delta v_\delta,\chi_\delta)=-(\nabla v_\delta,\nabla\chi_\delta),\qquad \forall v_\delta,\chi_\delta\in S_\delta.
	\end{equation}
	Here and in the sequel, $\delta=H$ and $\delta=h$ correspond to the coarse and fine grids, respectively.
	
	Let $0=t_0<t_1<\cdots<t_N=T$ be a uniform partition of $[0,T]$ with time step size $\tau=T/N$ and $t_n=n\tau$. We now formulate the two-grid mixed finite element method in the following algorithm.
	
	\begin{algorithm}[H]
		\caption{Two-grid mixed finite element method for the SH equation}
		\label{alg:two-grid}
		
		\noindent\textbf{Step 1 (Nonlinear problem on the coarse grid).}
		Let $u_H^0=R_Hu_0$ and $\omega_H^0=-\Delta_Hu_H^0$. For $n=0,1,\ldots,N-1$, find $(u_H^{n+1},\omega_H^{n+1})\in S_H\times S_H$ such that
		\begin{align}
			\left(\frac{u_H^{n+1}-u_H^n}{\tau},\chi_H\right)
			+\left(\frac{\nabla\omega_H^{n+1}+\nabla\omega_H^n}{2},\nabla\chi_H\right)
			-2\left(\frac{\nabla u_H^{n+1}+\nabla u_H^n}{2},\nabla\chi_H\right)\notag\\
			+\left(\frac{((u_H^{n+1})^2+(u_H^n)^2)(u_H^{n+1}+u_H^n)}{4},\chi_H\right)
			+(1-\epsilon)\left(\frac{u_H^{n+1}+u_H^n}{2},\chi_H\right)=0,
			\label{step1.1}\\
			(\omega_H^{n+1},v_H)=(\nabla u_H^{n+1},\nabla v_H),
			\label{step1.2}
		\end{align}
		for all $(\chi_H,v_H)\in S_H\times S_H$.
		
		\medskip
		\noindent\textbf{Step 2 (Linearized problem on the fine grid).}
		Let $u_h^0=R_hu_0$ and $\omega_h^0=-\Delta_hu_h^0$. Using the coarse-grid solution obtained in Step 1, we define
		\begin{align}
			\mathcal{N}_{H,h}^{n+1}
			=&\frac{(u_H^{n+1})^3+(u_H^n)^3}{2}
			+\frac32(u_H^{n+1})^2(u_h^{n+1}-u_H^{n+1}) +\frac32(u_H^n)^2(u_h^n-u_H^n).
			\label{eq:linearized-nonlinearity}
		\end{align}
		For $n=0,1,\ldots,N-1$, find $(u_h^{n+1},\omega_h^{n+1})\in S_h\times S_h$ such that
		\begin{align}
			\left(\frac{u_h^{n+1}-u_h^n}{\tau},\chi_h\right)
			+\left(\frac{\nabla\omega_h^{n+1}+\nabla\omega_h^n}{2},\nabla\chi_h\right)
			-2\left(\frac{\nabla u_h^{n+1}+\nabla u_h^n}{2},\nabla\chi_h\right)\notag\\
			+\left(\mathcal{N}_{H,h}^{n+1},\chi_h\right)
			+(1-\epsilon)\left(\frac{u_h^{n+1}+u_h^n}{2},\chi_h\right)=0,
			\label{twogrid1}\\
			(\omega_h^{n+1},v_h)=(\nabla u_h^{n+1},\nabla v_h),
			\label{twogrid2}
		\end{align}
		for all $(\chi_h,v_h)\in S_h\times S_h$.
		
	\end{algorithm}
	
	The main advantage of the proposed two-grid method is that the nonlinear problem is solved only on the coarse grid, while a linearized system is solved on the fine grid. Consequently, the computational cost can be significantly reduced compared with the standard fully implicit mixed finite element method on the fine grid.
	
	The Crank--Nicolson finite element scheme in Step 1 was introduced and analyzed in \cite{qi2024numerical}. In particular, the following existence and uniqueness result for the coarse-grid solution follows from \cite[Theorem 3.3]{qi2024numerical}.
	
	\begin{theorem}\label{thm:coarse-wellposed}
		Let $u_0\in H^2_{\mathrm{per}}(\Omega)$. Then the coarse-grid problem \eqref{step1.1}--\eqref{step1.2} admits a unique solution $(u_H^{n+1},\omega_H^{n+1})\in S_H\times S_H$ for each $n=0,1,\ldots,N-1$, provided $0<\tau<2/\epsilon$.
	\end{theorem}
	
	\begin{remark}
		We note that the fine-grid problem \eqref{twogrid1}--\eqref{twogrid2} is linear once the coarse-grid solution $u_H$ is known. By eliminating $\omega_h^{n+1}$ using \eqref{twogrid2}, we obtain the following bilinear form:
		\begin{align*}
			a_h(v_h,\chi_h)&=\left(\frac1\tau+\frac{1-\epsilon}{2}\right)(v_h,\chi_h)+\frac12(\Delta_hv_h,\Delta_h\chi_h)-(\nabla v_h,\nabla\chi_h)\\
			&\quad+\frac32((u_H^{n+1})^2v_h,\chi_h).
		\end{align*}
		By the definition of the discrete Laplacian and the Cauchy--Schwarz and Young inequalities, we have
		\[
		\|\nabla v_h\|^2=-(\Delta_hv_h,v_h)\leq\frac12\|\Delta_hv_h\|^2+\frac12\|v_h\|^2.
		\]
		Hence,
		\begin{align*}
			a_h(v_h,v_h)&=\left(\frac1\tau+\frac{1-\epsilon}{2}\right)\|v_h\|^2+\frac12\|\Delta_hv_h\|^2-\|\nabla v_h\|^2+\frac32\|u_H^{n+1}v_h\|^2\\
			&\geq\left(\frac1\tau-\frac{\epsilon}{2}\right)\|v_h\|^2.
		\end{align*}
		Thus, for $0<\tau<2/\epsilon$, the bilinear form $a_h$ is coercive on $S_h$. Since $a_h$ is also continuous, the existence and uniqueness of $u_h^{n+1}$ follow from the Lax--Milgram theorem. Moreover, $\omega_h^{n+1}=-\Delta_hu_h^{n+1}$ is uniquely determined by \eqref{twogrid2}. Hence, the fine-grid problem \eqref{twogrid1}--\eqref{twogrid2} admits a unique solution.
	\end{remark}

	\subsection{Stability estimates}
	
	In this subsection, we derive stability estimates for the two-grid mixed finite element method, which will be used in the subsequent error analysis. We first recall the unconditional energy stability of the coarse-grid scheme \eqref{step1.1}--\eqref{step1.2}, which was proved in \cite[Theorem 3.4]{qi2024numerical}.
	
	\begin{theorem}\label{thm:energy-stability}
		Let $u_0\in H^2_{\mathrm{per}}(\Omega)$ and let $\{(u_H^n,\omega_H^n)\}_{n=0}^N$ be the solution of the coarse-grid scheme \eqref{step1.1}--\eqref{step1.2}, with $u_H^0=R_Hu_0$ and $\omega_H^0=-\Delta_Hu_H^0$. Then, for any $\tau>0$, the following energy identity holds:
		\begin{equation}\label{eq:energy-stability}
			\frac{E(u_H^{n+1},\omega_H^{n+1})-E(u_H^n,\omega_H^n)}{\tau}
			+\left\|\frac{u_H^{n+1}-u_H^n}{\tau}\right\|^2=0,\qquad 0\leq n\leq N-1.
		\end{equation}
		Consequently, the coarse-grid scheme is unconditionally energy stable, that is,
		\begin{equation}\label{EnergyStability}
			E(u_H^{n+1},\omega_H^{n+1})\leq E(u_H^n,\omega_H^n),\qquad 0\leq n\leq N-1,
		\end{equation}
		where $E$ is defined in \eqref{energyFunctional}.
	\end{theorem}
	
	Based on the above energy stability, we obtain the following stability estimate for the coarse-grid solution.
	
	\begin{theorem}\label{TheoremStabilityStep1}
		Let $u_0\in H^2_{\mathrm{per}}(\Omega)$ and let $\{(u_H^n,\omega_H^n)\}_{n=0}^N$ be the solution of the coarse-grid scheme \eqref{step1.1}--\eqref{step1.2}, with $u_H^0=R_Hu_0$ and $\omega_H^0=-\Delta_Hu_H^0$. Then, for any $\tau>0$, the following stability estimate holds:
		\begin{equation}\label{result1}
			2\|\omega_H^n\|^2+\|u_H^n\|_{L^4}^4+4(1-\epsilon)\|u_H^n\|^2
			\leq 4\|\omega_H^0\|^2+2\|u_H^0\|_{L^4}^4+4(1-\epsilon)\|u_H^0\|^2+16|\Omega|,
		\end{equation}
		for all $1\leq n\leq N$, where $|\Omega|$ denotes the measure of $\Omega$.
	\end{theorem}
	
	\begin{proof}
		By the energy stability estimate \eqref{EnergyStability}, we have
		\[
		E(u_H^n,\omega_H^n)\leq E(u_H^0,\omega_H^0),\qquad 1\leq n\leq N.
		\]
		Using the definition of the energy functional \eqref{energyFunctional}, we obtain
		\begin{align}
			\frac12\|\omega_H^n\|^2+\frac14\|u_H^n\|_{L^4}^4+\frac{1-\epsilon}{2}\|u_H^n\|^2
			\leq \|\nabla u_H^n\|^2+\frac12\|\omega_H^0\|^2+\frac14\|u_H^0\|_{L^4}^4+\frac{1-\epsilon}{2}\|u_H^0\|^2.
			\label{eq:3.1}
		\end{align}
		Taking $v_H=u_H^n$ in \eqref{step1.2} and using the Cauchy--Schwarz and Young inequalities, we get
		\begin{equation}\label{eq:3.2}
			\|\nabla u_H^n\|^2=(\omega_H^n,u_H^n)\leq\frac14\|\omega_H^n\|^2+\|u_H^n\|^2.
		\end{equation}
		Moreover, by Young's inequality, we have
		\begin{equation}\label{eq:3.3}
			\|u_H^n\|^2=\int_\Omega (u_H^n)^2\,dx
			\leq\frac18\|u_H^n\|_{L^4}^4+2|\Omega|.
		\end{equation}
		Substituting \eqref{eq:3.2} and \eqref{eq:3.3} into \eqref{eq:3.1}, we obtain
		\begin{align*}
			\frac12\|\omega_H^n\|^2+\frac14\|u_H^n\|_{L^4}^4+\frac{1-\epsilon}{2}\|u_H^n\|^2
			&\leq\frac14\|\omega_H^n\|^2+\frac18\|u_H^n\|_{L^4}^4+2|\Omega|\\
			&\quad+\frac12\|\omega_H^0\|^2+\frac14\|u_H^0\|_{L^4}^4+\frac{1-\epsilon}{2}\|u_H^0\|^2.
		\end{align*}
		Finally, multiplying both sides by $8$ and rearranging the terms yield the desired estimate \eqref{result1}. The proof is complete.
	\end{proof}

	\section{Error estimates}\label{sec:4}
	
	In this section, we derive error estimates for the two-grid mixed finite element method proposed in Algorithm~\ref{alg:two-grid}. We first introduce some notation and recall several useful estimates which will be used in the subsequent error analysis.
	
	For convenience, we write $u^n=u(t_n)$, $\omega^n=\omega(t_n)$, and $t_{n+\frac12}=(t_n+t_{n+1})/2$. We also denote $u^{n+\frac12}=u(t_{n+\frac12})$ and $\omega^{n+\frac12}=\omega(t_{n+\frac12})$.
	
	Let $e_u^n=u_h^n-u^n$ and $e_\omega^n=\omega_h^n-\omega^n$. We decompose these errors as
	\begin{align}
		e_u^n&=\sigma_u^n+\rho_u^n,\qquad \sigma_u^n:=u_h^n-R_hu^n,\quad \rho_u^n:=R_hu^n-u^n,\label{def1}\\
		e_\omega^n&=\sigma_\omega^n+\rho_\omega^n,\qquad \sigma_\omega^n:=\omega_h^n-R_h\omega^n,\quad \rho_\omega^n:=R_h\omega^n-\omega^n.\label{def2}
	\end{align}
	By the definition of the Ritz projection $R_h$, we have
	\begin{equation}\label{def3}
		(\nabla\rho_u^n,\nabla\chi_h)=(\nabla\rho_\omega^n,\nabla\chi_h)=0,\qquad \forall\chi_h\in S_h.
	\end{equation}
	
	We also introduce the following temporal truncation errors:
	\begin{align}
		T_1^{n+\frac12}&:=\frac{u^{n+1}-u^n}{\tau}-u_t^{n+\frac12},\notag\\
		T_2^{n+\frac12}&:=\frac{u^{n+1}+u^n}{2}-u^{n+\frac12},\label{eq:truncation}\\
		T_3^{n+\frac12}&:=\frac{\omega^{n+1}+\omega^n}{2}-\omega^{n+\frac12}.\notag
	\end{align}
	To obtain the second-order convergence rate in time, we assume that the exact solution satisfies
	\begin{equation}\label{eq:regularity_assume}
		u_{ttt}\in L^\infty(0,T;L^2(\Omega)),\quad
		u_{tt}\in L^\infty(0,T;H^2(\Omega)),\quad
		\omega_{tt}\in L^\infty(0,T;L^2(\Omega)).
	\end{equation}
	
	By Taylor's formula with integral remainder, we have
	\begin{align*}
		T_1^{n+\frac12}
		&=\frac{1}{2\tau}\left(\int_{t_n}^{t_{n+\frac12}}(s-t_n)^2u_{ttt}(s)\,ds
		+\int_{t_{n+\frac12}}^{t_{n+1}}(t_{n+1}-s)^2u_{ttt}(s)\,ds\right),\\
		T_2^{n+\frac12}
		&=\frac12\left(\int_{t_n}^{t_{n+\frac12}}(s-t_n)u_{tt}(s)\,ds
		+\int_{t_{n+\frac12}}^{t_{n+1}}(t_{n+1}-s)u_{tt}(s)\,ds\right).
	\end{align*}
	Similarly, $T_3^{n+\frac12}$ admits the same integral representation as $T_2^{n+\frac12}$ with $u_{tt}$ replaced by $\omega_{tt}$. Hence, taking the corresponding norms and using \eqref{eq:regularity_assume}, we obtain
	\begin{align}
		\|T_1^{n+\frac12}\|&\leq\frac{\tau^2}{24}\|u_{ttt}\|_{L^\infty(0,T;L^2(\Omega))},\label{Estimate1}\\
		\|T_2^{n+\frac12}\|&\leq\frac{\tau^2}{8}\|u_{tt}\|_{L^\infty(0,T;L^2(\Omega))},\label{Estimate2}\\
		\|T_3^{n+\frac12}\|&\leq\frac{\tau^2}{8}\|\omega_{tt}\|_{L^\infty(0,T;L^2(\Omega))}.\label{Estimate3}
	\end{align}

	Next, we recall the following discrete Gagliardo--Nirenberg inequality (cf. \cite[Theorem 2.8]{liu2017error}) and the standard inverse inequality for finite element functions.
	
	\begin{lemma}\label{lem:discrete-GN}
		Let $\{\mathcal{T}_\delta\}$ be a quasi-uniform, shape-regular family of triangulations of $\Omega\subset\mathbb{R}^2$. Then there exists a constant $C>0$, independent of $\delta$, such that
		\begin{equation}\label{eq:discrete-GN}
			\|v_\delta\|_{L^\infty}\leq C\left(\|v_\delta\|+\|\Delta_\delta v_\delta\|\right),\qquad \forall v_\delta\in S_\delta.
		\end{equation}
		Moreover, the following inverse inequality holds:
		\begin{equation}\label{eq:inverse}
			\|v_\delta\|_{L^\infty}\leq C\delta^{-1}\|v_\delta\|,\qquad \forall v_\delta\in S_\delta.
		\end{equation}
	\end{lemma}
	
	Finally, we recall the following discrete Gronwall inequality, which will be used in the error estimates.
	
	\begin{lemma}[Discrete Gronwall inequality]\label{lem:discrete-Gronwall}
		Let $\tau>0$, $B\geq0$, and let $\{a_n\}$, $\{b_n\}$, $\{c_n\}$, and $\{\alpha_n\}$ be nonnegative sequences satisfying
		\[
		a_m+\tau\sum_{n=1}^m b_n\leq B+\tau\sum_{n=1}^m c_n+\tau\sum_{n=1}^m\alpha_n a_n,\qquad 1\leq m\leq N.
		\]
		If $\tau\alpha_n<1$ for all $1\leq n\leq N$, then
		\[
		a_m+\tau\sum_{n=1}^m b_n\leq\exp\left(\tau\sum_{n=1}^m\frac{\alpha_n}{1-\tau\alpha_n}\right)\left(B+\tau\sum_{n=1}^m c_n\right).
		\]
		In particular, if
		\[
		a_m+\tau\sum_{n=1}^m b_n\leq B+\tau\sum_{n=1}^{m-1}c_n+\tau\sum_{n=1}^{m-1}\alpha_n a_n,
		\]
		then
		\[
		a_m+\tau\sum_{n=1}^m b_n\leq\exp\left(\tau\sum_{n=1}^{m-1}\alpha_n\right)\left(B+\tau\sum_{n=1}^{m-1}c_n\right).
		\]
	\end{lemma}

	We state the following error estimate for the coarse-grid approximation, whose proof follows the arguments in \cite[Theorem 3.5]{qi2024numerical}.

	\begin{theorem}\label{theoremErrorStep1}
		Let $u$ be the weak solution of \eqref{eq:SH} defined in
		Section~\ref{sec-2}. Assume that
		\[
		u\in L^\infty(0,T;H^{q+3}_{\mathrm{per}}(\Omega)),\quad
		u_t\in L^\infty(0,T;H^{q+1}_{\mathrm{per}}(\Omega)),
		\]
		and
		\[
		u_{tt}\in L^\infty(0,T;H^2_{\mathrm{per}}(\Omega)),\quad
		u_{ttt}\in L^\infty(0,T;L^2_{\mathrm{per}}(\Omega)).
		\]
		Let $\{(u_H^n,\omega_H^n)\}_{n=0}^N$ be the solution
		of the coarse-grid scheme \eqref{step1.1}--\eqref{step1.2},
		with $u_H^0=R_Hu(0)$ and
		$\omega_H^0=-\Delta_Hu_H^0$.
		Suppose that $0<\tau<2/\epsilon$. Then, for sufficiently
		small $\tau$, there exists a constant $C>0$, independent
		of $H$ and $\tau$, such that
		\begin{equation}\label{eq:coarse-total-error}
			\max_{0\leq n\leq N}\|u^n-u_H^n\|
			\leq C(H^{q+1}+\tau^2).
		\end{equation}
	\end{theorem}

	We then have the error estimate for Step 2 of the two-grid mixed finite element method as follows.

	\begin{theorem}\label{thm:TG-error}
		Let $u$ be the weak solution of \eqref{eq:SH} defined in Section~\ref{sec-2}. Assume that
		\[
		u\in L^\infty(0,T;H^{q+3}_{\mathrm{per}}(\Omega)),\quad
		u_t\in L^\infty(0,T;H^{q+1}_{\mathrm{per}}(\Omega)),
		\]
		and
		\[
		u_{tt}\in L^\infty(0,T;H^2_{\mathrm{per}}(\Omega)),\quad
		u_{ttt}\in L^\infty(0,T;L^2_{\mathrm{per}}(\Omega)).
		\]
		Let $\{(u_h^n,\omega_h^n)\}_{n=0}^N$ be the solution of the fine-grid scheme \eqref{twogrid1}--\eqref{twogrid2}, with $u_h^0=R_hu(0)$ and $\omega_h^0=-\Delta_hu_h^0$. Suppose that $0<\tau<2/\epsilon$ and $\tau^2H^{-1}\leq1$. Then, for sufficiently small $\tau$, there exists a constant $C>0$, independent of $h$, $H$, and $\tau$, such that
		\begin{equation}\label{eq:TG-main-error}
			\max_{0\leq n\leq N}\|u^n-u_h^n\|
			\leq C\left(h^{q+1}+H^{2(q+1)}+\tau^2\right).
		\end{equation}
	\end{theorem}

	
	\begin{proof}
		
		First, using \eqref{twogrid2}, we have
		\begin{equation}\label{eq1}
			\left(\frac{\omega_h^{n+1}+\omega_h^n}{2},v_h\right)
			=\left(\frac{\nabla u_h^{n+1}+\nabla u_h^n}{2},\nabla v_h\right),\qquad \forall v_h\in S_h.
		\end{equation}
		On the other hand, evaluating the first equation of \eqref{eq:weak-mixed1} at $t_{n+\frac12}$ and using the truncation errors defined in \eqref{eq:truncation}, we obtain
		\begin{align}
			&	\left(\frac{u^{n+1}-u^n}{\tau},\chi_h\right)
			-(T_1^{n+\frac12},\chi_h)
			+\left(\frac{\nabla\omega^{n+1}+\nabla\omega^n}{2},\nabla\chi_h\right)
			-(\nabla T_3^{n+\frac12},\nabla\chi_h)\notag\\
			&\qquad	-2\left(\frac{\nabla u^{n+1}+\nabla u^n}{2},\nabla\chi_h\right)
			+2(\nabla T_2^{n+\frac12},\nabla\chi_h)
			+\left((u^{n+\frac12})^3,\chi_h\right)\notag\\
			&\qquad+(1-\epsilon)\left(\frac{u^{n+1}+u^n}{2},\chi_h\right)
			-(1-\epsilon)(T_2^{n+\frac12},\chi_h)=0,\qquad \forall\chi_h\in S_h.
			\label{eq2}
		\end{align}

		Subtracting \eqref{eq2} from \eqref{twogrid1}, we obtain
		\begin{align}
			&	\left(\frac{e_u^{n+1}-e_u^n}{\tau},\chi_h\right)
			+(T_1^{n+\frac12},\chi_h)
			+\left(\frac{\nabla e_\omega^{n+1}+\nabla e_\omega^n}{2},\nabla\chi_h\right)
			+(\nabla T_3^{n+\frac12},\nabla\chi_h)\notag\\
			&	\qquad-2\left(\frac{\nabla e_u^{n+1}+\nabla e_u^n}{2},\nabla\chi_h\right)
			-2(\nabla T_2^{n+\frac12},\nabla\chi_h)
			+\left(\mathcal{N}_{H,h}^{n+1}-(u^{n+\frac12})^3,\chi_h\right)\notag\\
			&\qquad	+(1-\epsilon)\left(\frac{e_u^{n+1}+e_u^n}{2},\chi_h\right)
			+(1-\epsilon)(T_2^{n+\frac12},\chi_h)=0,\qquad \forall\chi_h\in S_h.
			\label{eq3}
		\end{align}
		
		Moreover, subtracting the second equation of \eqref{eq:weak-mixed2} at $t_n$ and $t_{n+1}$ from \eqref{eq1}, we obtain
		\begin{equation}\label{eq4}
			\left(\frac{e_\omega^{n+1}+e_\omega^n}{2},v_h\right)
			=\left(\frac{\nabla e_u^{n+1}+\nabla e_u^n}{2},\nabla v_h\right),\qquad \forall v_h\in S_h.
		\end{equation}

		Using \eqref{def1}--\eqref{def3}, we obtain from \eqref{eq3} that
		\begin{align}
			&\left(\frac{\sigma_u^{n+1}-\sigma_u^n}{\tau},\chi_h\right)
			+\left(\frac{\rho_u^{n+1}-\rho_u^n}{\tau},\chi_h\right)
			+(T_1^{n+\frac12},\chi_h)\notag\\
			&\quad+\left(\frac{\nabla\sigma_\omega^{n+1}+\nabla\sigma_\omega^n}{2},\nabla\chi_h\right)
			+(\nabla T_3^{n+\frac12},\nabla\chi_h)
			-2\left(\frac{\nabla\sigma_u^{n+1}+\nabla\sigma_u^n}{2},\nabla\chi_h\right)\notag\\
			&\quad-2(\nabla T_2^{n+\frac12},\nabla\chi_h)
			+\left(\mathcal N_{H,h}^{n+1}-(u^{n+\frac12})^3,\chi_h\right)
			+(1-\epsilon)\left(\frac{\sigma_u^{n+1}+\sigma_u^n}{2},\chi_h\right)\notag\\
			&\quad+(1-\epsilon)\left(\frac{\rho_u^{n+1}+\rho_u^n}{2},\chi_h\right)
			+(1-\epsilon)(T_2^{n+\frac12},\chi_h)=0,\qquad \forall\chi_h\in S_h.
			\label{eq:358}
		\end{align}
		
		Similarly, from \eqref{eq4}, we have
		\begin{align}
			\left(\frac{\sigma_\omega^{n+1}+\sigma_\omega^n}{2},v_h\right)
			+\left(\frac{\rho_\omega^{n+1}+\rho_\omega^n}{2},v_h\right)
			=\left(\frac{\nabla\sigma_u^{n+1}+\nabla\sigma_u^n}{2},\nabla v_h\right),
			\label{eq:359}
		\end{align}
		for all $v_h\in S_h$.

		Taking $v_h=-\Delta_h(\sigma_u^{n+1}+\sigma_u^n)/2$
		in \eqref{eq:359}, and using the definition of the
		discrete Laplacian, we obtain
		\begin{align}
			&\left(\frac{\nabla\sigma_\omega^{n+1}+\nabla\sigma_\omega^n}{2},
			\frac{\nabla\sigma_u^{n+1}+\nabla\sigma_u^n}{2}\right)=\frac14\|\Delta_h(\sigma_u^{n+1}+\sigma_u^n)\|^2
			+\frac14(\rho_\omega^{n+1}+\rho_\omega^n,
			\Delta_h(\sigma_u^{n+1}+\sigma_u^n)).
			\label{eq:360}
		\end{align}

		Taking $\chi_h=(\sigma_u^{n+1}+\sigma_u^n)/2$ in \eqref{eq:358}, and using \eqref{eq:360} and the definition of the discrete Laplacian, we obtain
		\begin{align}
			&\frac{1}{2\tau}\left(\|\sigma_u^{n+1}\|^2-\|\sigma_u^n\|^2\right)
			+\frac{1}{2\tau}(\rho_u^{n+1}-\rho_u^n,\sigma_u^{n+1}+\sigma_u^n)
			+\frac12(T_1^{n+\frac12},\sigma_u^{n+1}+\sigma_u^n)\notag\\
			&\quad+\frac14\|\Delta_h(\sigma_u^{n+1}+\sigma_u^n)\|^2 
			+\frac14(\rho_\omega^{n+1}+\rho_\omega^n,
			\Delta_h(\sigma_u^{n+1}+\sigma_u^n))
			-\frac12\|\nabla(\sigma_u^{n+1}+\sigma_u^n)\|^2\notag\\
			&\quad
			+\left(\nabla T_3^{n+\frac12},\frac{\nabla\sigma_u^{n+1}+\nabla\sigma_u^n}{2}\right)-2\left(\nabla T_2^{n+\frac12},\frac{\nabla\sigma_u^{n+1}+\nabla\sigma_u^n}{2}\right)
			\notag\\
			&\quad	+\left(\mathcal N_{H,h}^{n+1}-(u^{n+\frac12})^3,\frac{\sigma_u^{n+1}+\sigma_u^n}{2}\right)+\frac{1-\epsilon}{4}\|\sigma_u^{n+1}+\sigma_u^n\|^2
			\notag\\
			&\quad+\frac{1-\epsilon}{4}(\rho_u^{n+1}+\rho_u^n,\sigma_u^{n+1}+\sigma_u^n)+\frac{1-\epsilon}{2}(T_2^{n+\frac12},\sigma_u^{n+1}+\sigma_u^n)=0.
			\label{eq:361}
		\end{align}
		
		By the definition of the discrete Laplacian, we have
		\[
		\left(\nabla T_i^{n+\frac12},
		\frac{\nabla\sigma_u^{n+1}+\nabla\sigma_u^n}{2}\right)
		=-\left(T_i^{n+\frac12},
		\frac{\Delta_h\sigma_u^{n+1}+\Delta_h\sigma_u^n}{2}\right),
		\qquad i=2,3.
		\]
		Substituting these identities into \eqref{eq:361}, we obtain
		\begin{align}
			&\frac{1}{2\tau}\left(\|\sigma_u^{n+1}\|^2-\|\sigma_u^n\|^2\right)
			+\frac{1}{2\tau}(\rho_u^{n+1}-\rho_u^n,
			\sigma_u^{n+1}+\sigma_u^n)
			+\frac12(T_1^{n+\frac12},\sigma_u^{n+1}+\sigma_u^n)\notag\\
			&\quad+\frac14\|\Delta_h(\sigma_u^{n+1}+\sigma_u^n)\|^2
			+\frac14(\rho_\omega^{n+1}+\rho_\omega^n,
			\Delta_h(\sigma_u^{n+1}+\sigma_u^n))
			-\frac12\|\nabla(\sigma_u^{n+1}+\sigma_u^n)\|^2\notag\\
			&\quad-\frac12(T_3^{n+\frac12},
			\Delta_h(\sigma_u^{n+1}+\sigma_u^n))
			+(T_2^{n+\frac12},
			\Delta_h(\sigma_u^{n+1}+\sigma_u^n))\notag\\
			&\quad+\left(\mathcal N_{H,h}^{n+1}-(u^{n+\frac12})^3,
			\frac{\sigma_u^{n+1}+\sigma_u^n}{2}\right)
			+\frac{1-\epsilon}{4}\|\sigma_u^{n+1}+\sigma_u^n\|^2\notag\\
			&\quad+\frac{1-\epsilon}{4}
			(\rho_u^{n+1}+\rho_u^n,\sigma_u^{n+1}+\sigma_u^n)
			+\frac{1-\epsilon}{2}
			(T_2^{n+\frac12},\sigma_u^{n+1}+\sigma_u^n)=0.
			\label{eq:361-revised}
		\end{align}

		Multiplying both sides of \eqref{eq:361-revised} by $2\tau$
		and rearranging the terms, we obtain
		\begin{align}
			&\|\sigma_u^{n+1}\|^2-\|\sigma_u^n\|^2
			+\frac{\tau}{2}\|\Delta_h(\sigma_u^{n+1}+\sigma_u^n)\|^2
			+\frac{(1-\epsilon)\tau}{2}\|\sigma_u^{n+1}+\sigma_u^n\|^2\notag\\
			&=-(\rho_u^{n+1}-\rho_u^n,\sigma_u^{n+1}+\sigma_u^n)
			-\tau(T_1^{n+\frac12},\sigma_u^{n+1}+\sigma_u^n)\notag\\
			&\quad+\tau(T_3^{n+\frac12},\Delta_h(\sigma_u^{n+1}+\sigma_u^n))
			-2\tau(T_2^{n+\frac12},\Delta_h(\sigma_u^{n+1}+\sigma_u^n))\notag\\
			&\quad+\tau\|\nabla(\sigma_u^{n+1}+\sigma_u^n)\|^2
			-2\tau\left(\mathcal N_{H,h}^{n+1}-(u^{n+\frac12})^3,
			\frac{\sigma_u^{n+1}+\sigma_u^n}{2}\right)\notag\\
			&\quad-\frac{(1-\epsilon)\tau}{2}
			(\rho_u^{n+1}+\rho_u^n,\sigma_u^{n+1}+\sigma_u^n)
			-(1-\epsilon)\tau(T_2^{n+\frac12},\sigma_u^{n+1}+\sigma_u^n)\notag\\
			&\quad-\frac{\tau}{2}(\rho_\omega^{n+1}+\rho_\omega^n,
			\Delta_h(\sigma_u^{n+1}+\sigma_u^n))\notag\\
			&:=I+II+\cdots+VIII+IX.
			\label{eq:362}
		\end{align}

		Next, we estimate the terms on the right-hand side of \eqref{eq:362}. First, using \eqref{Estimate1}--\eqref{Estimate3} and the Cauchy--Schwarz and Young inequalities, we estimate $I$--$V$ and $VII$--$VIII$ as follows, while the term $VI$ is estimated separately.
		
		For the first term, using the definition of $\rho_u^n$ and Lemma~\ref{lem:Ritz-error}, we have
		\begin{align}
			I&=-(\rho_u^{n+1}-\rho_u^n,\sigma_u^{n+1}+\sigma_u^n)\notag\\
			&\leq\frac{1}{2\tau}\|\rho_u^{n+1}-\rho_u^n\|^2+\frac{\tau}{2}\|\sigma_u^{n+1}+\sigma_u^n\|^2\notag\\
			&\leq C\tau h^{2(q+1)}\|u_t\|_{L^\infty(0,T;H^{q+1}(\Omega))}^2
			+\tau\left(\|\sigma_u^{n+1}\|^2+\|\sigma_u^n\|^2\right).
			\label{eq:I-est}
		\end{align}
		
		For the second term, using \eqref{Estimate1}, we obtain
		\begin{align}
			II&=-\tau(T_1^{n+\frac12},\sigma_u^{n+1}+\sigma_u^n)\notag\\
			&\leq\frac{\tau}{2}\|T_1^{n+\frac12}\|^2+\frac{\tau}{2}\|\sigma_u^{n+1}+\sigma_u^n\|^2\notag\\
			&\leq\frac{\tau^5}{1152}\|u_{ttt}\|_{L^\infty(0,T;L^2(\Omega))}^2
			+\tau\left(\|\sigma_u^{n+1}\|^2+\|\sigma_u^n\|^2\right).
			\label{eq:II-est}
		\end{align}
		
		Similarly, using \eqref{Estimate2}--\eqref{Estimate3} and Young's inequality, we have
		\begin{align}
			III&=\tau(T_3^{n+\frac12},\Delta_h(\sigma_u^{n+1}+\sigma_u^n))\notag\\
			&\leq8\tau\|T_3^{n+\frac12}\|^2+\frac{\tau}{32}\|\Delta_h(\sigma_u^{n+1}+\sigma_u^n)\|^2\notag\\
			&\leq\frac{\tau^5}{8}\|\omega_{tt}\|_{L^\infty(0,T;L^2(\Omega))}^2
			+\frac{\tau}{32}\|\Delta_h(\sigma_u^{n+1}+\sigma_u^n)\|^2,
			\label{eq:III-est}\\
			IV&=-2\tau(T_2^{n+\frac12},\Delta_h(\sigma_u^{n+1}+\sigma_u^n))\notag\\
			&\leq32\tau\|T_2^{n+\frac12}\|^2+\frac{\tau}{32}\|\Delta_h(\sigma_u^{n+1}+\sigma_u^n)\|^2\notag\\
			&\leq\frac{\tau^5}{2}\|u_{tt}\|_{L^\infty(0,T;L^2(\Omega))}^2
			+\frac{\tau}{32}\|\Delta_h(\sigma_u^{n+1}+\sigma_u^n)\|^2.
			\label{eq:IV-est}
		\end{align}
		
		Next, by the definition of the discrete Laplacian and Young's inequality, we get
		\begin{align}
			V&=\tau\|\nabla(\sigma_u^{n+1}+\sigma_u^n)\|^2
			=-\tau(\Delta_h(\sigma_u^{n+1}+\sigma_u^n),\sigma_u^{n+1}+\sigma_u^n)\notag\\
			&\leq8\tau\|\sigma_u^{n+1}+\sigma_u^n\|^2
			+\frac{\tau}{32}\|\Delta_h(\sigma_u^{n+1}+\sigma_u^n)\|^2\notag\\
			&\leq16\tau\left(\|\sigma_u^{n+1}\|^2+\|\sigma_u^n\|^2\right)
			+\frac{\tau}{32}\|\Delta_h(\sigma_u^{n+1}+\sigma_u^n)\|^2.
			\label{eq:V-est}
		\end{align}

		For the seventh term, using Young's inequality and Lemma~\ref{lem:Ritz-error}, we obtain
		\begin{align}
			VII&=-\frac{(1-\epsilon)\tau}{2}(\rho_u^{n+1}+\rho_u^n,\sigma_u^{n+1}+\sigma_u^n)\notag\\
			&\leq\frac{(1-\epsilon)^2\tau}{8}\|\rho_u^{n+1}+\rho_u^n\|^2
			+\frac{\tau}{2}\|\sigma_u^{n+1}+\sigma_u^n\|^2\notag\\
			&\leq\frac{(1-\epsilon)^2\tau}{4}\left(\|\rho_u^{n+1}\|^2+\|\rho_u^n\|^2\right)
			+\tau\left(\|\sigma_u^{n+1}\|^2+\|\sigma_u^n\|^2\right)\notag\\
			&\leq C(1-\epsilon)^2\tau h^{2(q+1)}
			\|u\|_{L^\infty(0,T;H^{q+1}(\Omega))}^2
			+\tau\left(\|\sigma_u^{n+1}\|^2+\|\sigma_u^n\|^2\right)\notag\\
			&\leq C\tau h^{2(q+1)}
			+\tau\left(\|\sigma_u^{n+1}\|^2+\|\sigma_u^n\|^2\right).
			\label{eq:VII-est}
		\end{align}

		Next, using \eqref{Estimate2} and Young's inequality, we have
		\begin{align}
			VIII&=-(1-\epsilon)\tau(T_2^{n+\frac12},\sigma_u^{n+1}+\sigma_u^n)\notag\\
			&\leq\frac{(1-\epsilon)^2\tau}{2}\|T_2^{n+\frac12}\|^2
			+\frac{\tau}{2}\|\sigma_u^{n+1}+\sigma_u^n\|^2\notag\\
			&\leq\frac{(1-\epsilon)^2\tau^5}{128}\|u_{tt}\|_{L^\infty(0,T;L^2(\Omega))}^2
			+\tau\left(\|\sigma_u^{n+1}\|^2+\|\sigma_u^n\|^2\right)\notag\\
			&\leq C\tau^5+\tau\left(\|\sigma_u^{n+1}\|^2+\|\sigma_u^n\|^2\right).
			\label{eq:VIII-est}
		\end{align}

		Finally, using the Cauchy--Schwarz and Young inequalities
		and Lemma~\ref{lem:Ritz-error}, we obtain
		\begin{align}
			IX&=-\frac{\tau}{2}(\rho_\omega^{n+1}+\rho_\omega^n,
			\Delta_h(\sigma_u^{n+1}+\sigma_u^n))\notag\\
			&\leq 2\tau\|\rho_\omega^{n+1}+\rho_\omega^n\|^2
			+\frac{\tau}{32}
			\|\Delta_h(\sigma_u^{n+1}+\sigma_u^n)\|^2\notag\\
			&\leq 4\tau\left(\|\rho_\omega^{n+1}\|^2
			+\|\rho_\omega^n\|^2\right)
			+\frac{\tau}{32}
			\|\Delta_h(\sigma_u^{n+1}+\sigma_u^n)\|^2\notag\\
			&\leq C\tau h^{2(q+1)}
			\|\omega\|_{L^\infty(0,T;H^{q+1}(\Omega))}^2
			+\frac{\tau}{32}
			\|\Delta_h(\sigma_u^{n+1}+\sigma_u^n)\|^2.
			\label{eq:IX-est}
		\end{align}

		Combining \eqref{eq:I-est}--\eqref{eq:V-est} and
		\eqref{eq:VII-est}--\eqref{eq:IX-est}, we obtain
		\begin{align}
			&I+II+III+IV+V+VII+VIII+IX\notag\\
			&\leq C\tau\left(h^{2(q+1)}+\tau^4
			+\|\sigma_u^{n+1}\|^2+\|\sigma_u^n\|^2\right) +\frac{\tau}{8}
			\|\Delta_h(\sigma_u^{n+1}+\sigma_u^n)\|^2.
			\label{eq:linear-error-est}
		\end{align}

		Next, we estimate the nonlinear term $VI$ in \eqref{eq:362}. By the definition of $\mathcal{N}_{H,h}^{n+1}$, we have
		\begin{align}
			VI&=-2\tau\left(\mathcal{N}_{H,h}^{n+1}-(u^{n+\frac12})^3,\frac{\sigma_u^{n+1}+\sigma_u^n}{2}\right)\notag\\
			&=-\tau\left((u_H^{n+1})^3-(u^{n+1})^3+3(u_H^{n+1})^2(u_h^{n+1}-u_H^{n+1}),\frac{\sigma_u^{n+1}+\sigma_u^n}{2}\right)\notag\\
			&\quad-\tau\left((u_H^n)^3-(u^n)^3+3(u_H^n)^2(u_h^n-u_H^n),\frac{\sigma_u^{n+1}+\sigma_u^n}{2}\right)\notag\\
			&\quad-2\tau\left(\frac{(u^{n+1})^3+(u^n)^3}{2}-\left(\frac{u^{n+1}+u^n}{2}\right)^3,\frac{\sigma_u^{n+1}+\sigma_u^n}{2}\right)\notag\\
			&\quad-2\tau\left(\left(\frac{u^{n+1}+u^n}{2}\right)^3-(u^{n+\frac12})^3,\frac{\sigma_u^{n+1}+\sigma_u^n}{2}\right)\notag\\
			&=:VI_1+VI_2+VI_3+VI_4.
			\label{NonelinearEstimate1}
		\end{align}

		We first estimate $VI_1$. By Lemma~\ref{lem:discrete-GN}, there exists a constant $C>0$, independent of $h$, such that
		\begin{equation}\label{eq:sobolevEmbedding}
			\|\sigma_u^{n+1}+\sigma_u^n\|_{L^\infty}^2
			\leq C\left(\|\Delta_h(\sigma_u^{n+1}+\sigma_u^n)\|^2+\|\sigma_u^{n+1}+\sigma_u^n\|^2\right).
		\end{equation}
		Moreover, using the identity $a^3-b^3=3b^2(a-b)+3b(a-b)^2+(a-b)^3$ for all $a,b\in\mathbb{R}$, we obtain
		\begin{align}
			&(u_H^{n+1})^3-(u^{n+1})^3+3(u_H^{n+1})^2(u_h^{n+1}-u_H^{n+1})\notag\\
			&=(u_H^{n+1})^3-(u^{n+1})^3+3(u_H^{n+1})^2(u^{n+1}-u_H^{n+1})+3(u_H^{n+1})^2(u_h^{n+1}-u^{n+1})\notag\\
			&=-3u_H^{n+1}(u^{n+1}-u_H^{n+1})^2-(u^{n+1}-u_H^{n+1})^3
			+3(u_H^{n+1})^2(\sigma_u^{n+1}+\rho_u^{n+1}).
			\label{cubeIdentity}
		\end{align}
		Thus, substituting \eqref{cubeIdentity} into $VI_1$, we have
		\begin{align}
			VI_1&=\frac{\tau}{2}\left(3u_H^{n+1}(u^{n+1}-u_H^{n+1})^2+(u^{n+1}-u_H^{n+1})^3,\sigma_u^{n+1}+\sigma_u^n\right)\notag\\
			&\quad-\frac{3\tau}{2}\left((u_H^{n+1})^2\sigma_u^{n+1},\sigma_u^{n+1}+\sigma_u^n\right)
			-\frac{3\tau}{2}\left((u_H^{n+1})^2\rho_u^{n+1},\sigma_u^{n+1}+\sigma_u^n\right)\notag\\
			&=:VI_{1,1}+VI_{1,2}+VI_{1,3}.
			\label{eq:VI1-decomposition}
		\end{align}

		We first estimate $VI_{1,1}$. By the Cauchy--Schwarz and H\"older inequalities, we have
		\begin{align}
			VI_{1,1}
			&=\frac{\tau}{2}\left(3u_H^{n+1}(u^{n+1}-u_H^{n+1})^2+(u^{n+1}-u_H^{n+1})^3,\sigma_u^{n+1}+\sigma_u^n\right)\notag\\
			&\leq\frac{\tau}{2}\|u^{n+1}-u_H^{n+1}\|^2
			\|2u_H^{n+1}+u^{n+1}\|_{L^\infty}
			\|\sigma_u^{n+1}+\sigma_u^n\|_{L^\infty}.
			\label{eq:VI11-first}
		\end{align}
		
		We now estimate the terms on the right-hand side of \eqref{eq:VI11-first}. Since $\Omega\subset\mathbb{R}^2$, we have the Sobolev embedding $H^4(\Omega)\hookrightarrow W^{1,\infty}(\Omega)$. By Lemma~\ref{lem:Ritz-error}, we obtain
		\begin{align}
			\|R_Hu^{n+1}-u^{n+1}\|_{L^\infty}
			\leq CH\|u^{n+1}\|_{W^{1,\infty}(\Omega)}
			\leq CH\|u^{n+1}\|_{H^4(\Omega)}
			\leq CH\|u\|_{L^\infty(0,T;H^4(\Omega))}.
			\label{eq:Ritz-Linfty}
		\end{align}
		Moreover, using the inverse inequality \eqref{eq:inverse}, Theorem~\ref{theoremErrorStep1}, the assumption $\tau^2H^{-1}\leq1$, and the Sobolev embedding inequality $L^{\infty}(\Omega) \hookrightarrow H^2(\Omega)$, we have
		\begin{align}
			\|u_H^{n+1}\|_{L^\infty}
			&\leq\|u_H^{n+1}-R_Hu^{n+1}\|_{L^\infty}
			+\|R_Hu^{n+1}-u^{n+1}\|_{L^\infty}
			+\|u^{n+1}\|_{L^\infty}\notag\\
			&\leq CH^{-1}\|u_H^{n+1}-R_Hu^{n+1}\|
			+CH\|u\|_{L^\infty(0,T;H^4(\Omega))}
			+C\|u\|_{L^\infty(0,T;H^2(\Omega))}\notag\\
			&\leq C\left(H^{-1}(H^{q+1}+\tau^2)+\|u\|_{L^\infty(0,T;H^4(\Omega))}\right)\leq C,
			\label{eq:coarse-Linfty}
		\end{align}
		which implies that
		\begin{equation}\label{eq:VI11-coefficient}
			\|2u_H^{n+1}+u^{n+1}\|_{L^\infty}\leq C.
		\end{equation}
		
		Substituting \eqref{eq:VI11-coefficient} into \eqref{eq:VI11-first}, and using the discrete Gagliardo--Nirenberg inequality \eqref{eq:sobolevEmbedding} and Young's inequality, we get
		\begin{align}
			VI_{1,1}
			&\leq C\tau\|u^{n+1}-u_H^{n+1}\|^2
			\left(\|\Delta_h(\sigma_u^{n+1}+\sigma_u^n)\|^2
			+\|\sigma_u^{n+1}+\sigma_u^n\|^2\right)^{1/2}\notag\\
			&\leq C\tau\|u^{n+1}-u_H^{n+1}\|^4
			+\frac{\tau}{64}\left(\|\Delta_h(\sigma_u^{n+1}+\sigma_u^n)\|^2
			+\|\sigma_u^{n+1}+\sigma_u^n\|^2\right)\notag\\
			&\leq C\tau\left(H^{4(q+1)}+\tau^8\right)
			+\frac{\tau}{64}\|\Delta_h(\sigma_u^{n+1}+\sigma_u^n)\|^2
			+\frac{\tau}{32}\left(\|\sigma_u^{n+1}\|^2+\|\sigma_u^n\|^2\right),
			\label{eq:VI11-est}
		\end{align}
		where we used the coarse-grid error estimate \eqref{eq:coarse-total-error} in the last inequality.

		Next, using the Cauchy--Schwarz inequality and \eqref{eq:coarse-Linfty}, we obtain
		\begin{align}
			VI_{1,2}
			&=-\frac{3\tau}{2}\left((u_H^{n+1})^2\sigma_u^{n+1},\sigma_u^{n+1}+\sigma_u^n\right)\notag\\
			&\leq C\tau\|u_H^{n+1}\|_{L^\infty}^2\|\sigma_u^{n+1}\|\|\sigma_u^{n+1}+\sigma_u^n\|\notag\\
			&\leq C\tau\left(\|\sigma_u^{n+1}\|^2+\|\sigma_u^n\|^2\right).
			\label{eq:VI12-est}
		\end{align}
		
		Similarly, using Young's inequality and Lemma~\ref{lem:Ritz-error}, we have
		\begin{align}
			VI_{1,3}
			&=-\frac{3\tau}{2}\left((u_H^{n+1})^2\rho_u^{n+1},\sigma_u^{n+1}+\sigma_u^n\right)\notag\\
			&\leq C\tau\|u_H^{n+1}\|_{L^\infty}^2\|\rho_u^{n+1}\|\|\sigma_u^{n+1}+\sigma_u^n\|\notag\\
			&\leq C\tau\|\rho_u^{n+1}\|^2+C\tau\left(\|\sigma_u^{n+1}\|^2+\|\sigma_u^n\|^2\right)\notag\\
			&\leq C\tau h^{2(q+1)}\|u\|_{L^\infty(0,T;H^{q+1}(\Omega))}^2
			+C\tau\left(\|\sigma_u^{n+1}\|^2+\|\sigma_u^n\|^2\right).
			\label{eq:VI13-est}
		\end{align}
		
		Combining \eqref{eq:VI11-est}--\eqref{eq:VI13-est}, we obtain
		\begin{align}
			VI_1
			&\leq C\tau\left(h^{2(q+1)}+H^{4(q+1)}+\tau^8+\|\sigma_u^{n+1}\|^2+\|\sigma_u^n\|^2\right) +\frac{\tau}{64}\|\Delta_h(\sigma_u^{n+1}+\sigma_u^n)\|^2.
			\label{NonelinearEstimate5}
		\end{align}

		Similarly, using the same arguments as in the estimate of $VI_1$, we obtain
		\begin{align}
			VI_2
			&=-\tau\left((u_H^n)^3-(u^n)^3+3(u_H^n)^2(u_h^n-u_H^n),\frac{\sigma_u^{n+1}+\sigma_u^n}{2}\right)\notag\\
			&\leq C\tau\left(h^{2(q+1)}+H^{4(q+1)}+\tau^8+\|\sigma_u^{n+1}\|^2+\|\sigma_u^n\|^2\right) +\frac{\tau}{64}\|\Delta_h(\sigma_u^{n+1}+\sigma_u^n)\|^2.
			\label{NonelinearEstimate2}
		\end{align}

		Next, we estimate $VI_3$. Using the identity
		\[
		\frac{a^3+b^3}{2}-\left(\frac{a+b}{2}\right)^3
		=\frac38(a+b)(a-b)^2,\qquad \forall a,b\in\mathbb{R},
		\]
		we obtain
		\begin{align}
			VI_3
			&=-2\tau\left(\frac{(u^{n+1})^3+(u^n)^3}{2}
			-\left(\frac{u^{n+1}+u^n}{2}\right)^3,
			\frac{\sigma_u^{n+1}+\sigma_u^n}{2}\right)\notag\\
			&=-\frac{3\tau}{8}\left((u^{n+1}+u^n)(u^{n+1}-u^n)^2,
			\sigma_u^{n+1}+\sigma_u^n\right)\notag\\
			&\leq\frac{3\tau}{8}\left(\|u^{n+1}\|+\|u^n\|\right)
			\|u^{n+1}-u^n\|_{L^4}^2
			\|\sigma_u^{n+1}+\sigma_u^n\|_{L^\infty}\notag\\
			&\leq C\tau^3\|u\|_{L^\infty(0,T;L^2(\Omega))}
			\|u_t\|_{L^\infty(0,T;L^4(\Omega))}^2
			\|\sigma_u^{n+1}+\sigma_u^n\|_{L^\infty}\notag\\
			&\leq C\tau^3\left(\|\Delta_h(\sigma_u^{n+1}+\sigma_u^n)\|^2
			+\|\sigma_u^{n+1}+\sigma_u^n\|^2\right)^{1/2}\notag\\
			&\leq C\tau^5+\frac{\tau}{64}\left(\|\Delta_h(\sigma_u^{n+1}+\sigma_u^n)\|^2
			+\|\sigma_u^{n+1}+\sigma_u^n\|^2\right)\notag\\
			&\leq C\tau^5+\frac{\tau}{64}\|\Delta_h(\sigma_u^{n+1}+\sigma_u^n)\|^2
			+\frac{\tau}{32}\left(\|\sigma_u^{n+1}\|^2+\|\sigma_u^n\|^2\right).
			\label{NonelinearEstimate3}
		\end{align}
		Here, we used
		\[
		\|u^{n+1}-u^n\|_{L^4}
		\leq\int_{t_n}^{t_{n+1}}\|u_t(s)\|_{L^4}\,ds
		\leq\tau\|u_t\|_{L^\infty(0,T;L^4(\Omega))},
		\]
		together with the discrete Gagliardo--Nirenberg inequality
		\eqref{eq:sobolevEmbedding} and Young's inequality.
		
		Finally, we estimate $VI_4$. Using the identity
		\[
		a^3-b^3=(a-b)(a^2+ab+b^2),\qquad \forall a,b\in\mathbb{R},
		\]
		we have
		\begin{align}
			VI_4
			&=-2\tau\left(\left(\frac{u^{n+1}+u^n}{2}\right)^3
			-(u^{n+\frac12})^3,\frac{\sigma_u^{n+1}+\sigma_u^n}{2}\right)\notag\\
			&=-\tau\left(T_2^{n+\frac12}
			\left[\left(\frac{u^{n+1}+u^n}{2}\right)^2
			+\frac{u^{n+1}+u^n}{2}u^{n+\frac12}
			+(u^{n+\frac12})^2\right],
			\sigma_u^{n+1}+\sigma_u^n\right)\notag\\
			&\leq C\tau\|T_2^{n+\frac12}\|
			\left(\|u^{n+1}\|_{L^4}^2+\|u^n\|_{L^4}^2
			+\|u^{n+\frac12}\|_{L^4}^2\right)
			\|\sigma_u^{n+1}+\sigma_u^n\|_{L^\infty}\notag\\
			&\leq C\tau^3\|u_{tt}\|_{L^\infty(0,T;L^2(\Omega))}
			\|u\|_{L^\infty(0,T;L^4(\Omega))}^2
			\|\sigma_u^{n+1}+\sigma_u^n\|_{L^\infty}\notag\\
			&\leq C\tau^3\left(
			\|\Delta_h(\sigma_u^{n+1}+\sigma_u^n)\|^2
			+\|\sigma_u^{n+1}+\sigma_u^n\|^2
			\right)^{1/2}\notag\\
			&\leq C\tau^5
			+\frac{\tau}{64}\|\Delta_h(\sigma_u^{n+1}+\sigma_u^n)\|^2
			+\frac{\tau}{32}\left(\|\sigma_u^{n+1}\|^2+\|\sigma_u^n\|^2\right).
			\label{NonelinearEstimate4}
		\end{align}
		Here, we used \eqref{Estimate2}, the discrete Gagliardo--Nirenberg inequality \eqref{eq:sobolevEmbedding}, and Young's inequality.
		
		Combining \eqref{NonelinearEstimate5}, \eqref{NonelinearEstimate2},
		\eqref{NonelinearEstimate3}, and \eqref{NonelinearEstimate4}, we obtain
		\begin{align}
			VI&=VI_1+VI_2+VI_3+VI_4\notag\\
			&\leq C\tau\left(h^{2(q+1)}+H^{4(q+1)}+\tau^4
			+\|\sigma_u^{n+1}\|^2+\|\sigma_u^n\|^2\right) +\frac{\tau}{16}
			\|\Delta_h(\sigma_u^{n+1}+\sigma_u^n)\|^2.
			\label{eq:VI-est}
		\end{align}

		Substituting \eqref{eq:linear-error-est} and
		\eqref{eq:VI-est} into \eqref{eq:362}, and using
		$0<\epsilon<1$, we obtain
		\begin{align}
			&\|\sigma_u^{n+1}\|^2-\|\sigma_u^n\|^2
			+\frac{\tau}{4}
			\|\Delta_h(\sigma_u^{n+1}+\sigma_u^n)\|^2\notag\\
			&\qquad\leq C\tau\left(
			\|\sigma_u^{n+1}\|^2+\|\sigma_u^n\|^2\right)
			+C\tau\left(h^{2(q+1)}+H^{4(q+1)}+\tau^4\right).
			\label{eq:TG-error-recursion}
		\end{align}

		Summing \eqref{eq:TG-error-recursion} over $n=0,1,\ldots,m-1$, for $1\leq m\leq N$, we have
		\begin{align}
			&\|\sigma_u^m\|^2
			+\frac{\tau}{4}\sum_{n=0}^{m-1}
			\|\Delta_h(\sigma_u^{n+1}+\sigma_u^n)\|^2\notag\\
			&\qquad\leq \|\sigma_u^0\|^2
			+C\tau\sum_{n=0}^{m-1}
			\left(\|\sigma_u^{n+1}\|^2+\|\sigma_u^n\|^2\right)
			+C\left(h^{2(q+1)}+H^{4(q+1)}+\tau^4\right).
			\label{eq:TG-error-sum}
		\end{align}
		Since $u_h^0=R_hu_0$, we have $\sigma_u^0=0$. Thus, for sufficiently small $\tau$, applying the discrete Gronwall inequality in Lemma~\ref{lem:discrete-Gronwall}, we obtain
		\begin{equation}\label{eq:TG-projected-error}
			\max_{0\leq n\leq N}\|\sigma_u^n\|^2
			+\tau\sum_{n=0}^{N-1}
			\|\Delta_h(\sigma_u^{n+1}+\sigma_u^n)\|^2
			\leq C\left(h^{2(q+1)}+H^{4(q+1)}+\tau^4\right).
		\end{equation}
		Consequently,
		\begin{equation}\label{ending1}
			\max_{0\leq n\leq N}\|\sigma_u^n\|
			\leq C\left(h^{q+1}+H^{2(q+1)}+\tau^2\right).
		\end{equation}
		Finally, by the triangle inequality, Lemma~\ref{lem:Ritz-error}, and \eqref{ending1}, we have
		\begin{align*}
			\max_{0\leq n\leq N}\|u^n-u_h^n\|
			&\leq\max_{0\leq n\leq N}
			\left(\|\rho_u^n\|+\|\sigma_u^n\|\right) \leq C\left(h^{q+1}+H^{2(q+1)}+\tau^2\right),
		\end{align*}
		which completes the proof.
		
	\end{proof}

	\section{Numerical experiments}\label{sec:numerical}
	
	In this section, we present numerical experiments to investigate the accuracy and efficiency of the proposed two-grid mixed finite element method. We first examine the convergence rates and compare the CPU times with those of the standard fully implicit mixed finite element method. We then compare the numerical solutions with the exact solutions at different times.

	\subsection{Test problem and implementation}
	
	We consider the following forced SH equation:
	\begin{equation}\label{eq:SH-forced}
		\begin{cases}
			\partial_t u+\Delta^2u+2\Delta u+u^3+(1-\epsilon)u=F(x,y,t),
			&\text{in }\Omega\times(0,T],\\
			u(x,y,0)=u_e(x,y,0),&\text{in }\Omega,
		\end{cases}
	\end{equation}
	subject to periodic boundary conditions, where $\Omega=(0,2)^2$ and $\epsilon=0.1$. The forcing term $F$ is chosen such that the exact solution is given by
	\begin{equation}\label{eq:SH-exact}
		u_e(x,y,t)=e^{-t}\cos(\pi x)\cos(2\pi y).
	\end{equation}
	Substituting \eqref{eq:SH-exact} into \eqref{eq:SH-forced}, we obtain
	\begin{align}
		F(x,y,t)
		&=(25\pi^4-10\pi^2-0.1)e^{-t}\cos(\pi x)\cos(2\pi y)+e^{-3t}\cos^3(\pi x)\cos^3(2\pi y).
		\label{eq:SH-force}
	\end{align}
	Moreover, the exact solution for the auxiliary variable $\omega=-\Delta u$ is given by
	\begin{equation}\label{eq:omega-exact}
		\omega_e(x,y,t)=5\pi^2u_e(x,y,t).
	\end{equation}
	
	We use continuous piecewise linear finite elements for the spatial discretization and the Crank--Nicolson scheme for the time discretization. For the two-grid method, the nonlinear problem in Step 1 of Algorithm~\ref{alg:two-grid} is solved on the coarse grid using Newton's method. The coarse-grid solution is then used to construct the linearized problem on the fine grid. For comparison, we also solve the fully nonlinear mixed finite element scheme directly on the fine grid using Newton's method.
	
	Let $M_H$ and $M_h$ denote the numbers of subdivisions in each spatial direction on the coarse and fine grids, respectively. We choose $M_h=M_H^2/2$, which gives
	\begin{equation}\label{eq:mesh-relation}
		H=\frac{2}{M_H},\qquad h=\frac{2}{M_h}=\frac{4}{M_H^2}=H^2.
	\end{equation}
	
	To measure the numerical errors for $u$, we define
	\begin{align}
		E_u^{\mathrm{Newton}}
		&:=\max_{0\leq n\leq N}\|u_e(t_n)-u_{h,\mathrm{Newton}}^n\|,\notag\\
		E_u^{\mathrm{TG}}
		&:=\max_{0\leq n\leq N}\|u_e(t_n)-u_{h,\mathrm{TG}}^n\|,
		\label{eq:u-error}
	\end{align}
	where $u_{h,\mathrm{Newton}}^n$ and $u_{h,\mathrm{TG}}^n$ denote the numerical solutions obtained by the standard fully implicit mixed finite element method using Newton's method and the proposed two-grid method, respectively. Similarly, we define the errors for $\omega$ by
	\begin{align}
		E_\omega^{\mathrm{Newton}}
		&:=\max_{0\leq n\leq N}\|\omega_e(t_n)-\omega_{h,\mathrm{Newton}}^n\|,\notag\\
		E_\omega^{\mathrm{TG}}
		&:=\max_{0\leq n\leq N}\|\omega_e(t_n)-\omega_{h,\mathrm{TG}}^n\|.
		\label{eq:omega-error}
	\end{align}
	The corresponding convergence rates are computed by
	\begin{equation}\label{eq:space-rate}
		\mathrm{Order}=\frac{\log(E_{j-1}/E_j)}{\log(h_{j-1}/h_j)},
	\end{equation}
	where $E_j$ denotes the error corresponding to the fine mesh size $h_j$.
	
	\subsection{Convergence rates and computational efficiency}
	
	We first investigate the convergence rates of the proposed two-grid method. We choose $\tau=h=H^2$ and set $T=1$. Since $q=1$, the error estimate in Theorem~\ref{thm:TG-error} gives
	\[
	\max_{0\leq n\leq N}\|u(t_n)-u_h^n\|
	\leq C(h^2+H^4+\tau^2)=O(h^2).
	\]
	Although an error estimate for $\omega_h^n$ is not established in this paper, we also investigate its numerical convergence for comparison and applications, since $\omega=-\Delta u$ is an important variable in the mixed formulation. Tables~\ref{tab:SH-space} and \ref{tab:SH-omega} present the $L^2(\Omega)$ errors, the corresponding convergence rates, and the CPU times for $u_h^n$ and $\omega_h^n$, respectively.
	
	\begin{table}[htbp]
		\centering
		\begin{tabular}{|c|c|c|c|c|c|c|c|c|}
			\hline
			$\tau$ & $H$ & $h$
			& $E_u^{\mathrm{Newton}}$ & Order & $\mathrm{CPU}_{\mathrm{Newton}}$
			& $E_u^{\mathrm{TG}}$ & Order & $\mathrm{CPU}_{\mathrm{TG}}$\\
			\hline
			$2^{-2}$ & $2^{-1}$ & $2^{-2}$
			& 0.262115 & --- & 0.038
			& 0.262099 & --- & 0.016\\
			\hline
			$2^{-4}$ & $2^{-2}$ & $2^{-4}$
			& 0.037942 & 1.39 & 2.504
			& 0.037807 & 1.40 & 0.436\\
			\hline
			$2^{-6}$ & $2^{-3}$ & $2^{-6}$
			& 0.002474 & 1.97 & 196.691
			& 0.002396 & 1.99 & 21.922\\
			\hline
			$2^{-8}$ & $2^{-4}$ & $2^{-8}$
			& 0.000135 & 2.10 & 31178.4
			& 0.000123 & 2.14 & 1450.68\\
			\hline
		\end{tabular}
		\caption{$L^2$ errors, convergence rates, and CPU times (in seconds) for $u_h^n$ at $T=1$ with $\tau=h=H^2$ and $\epsilon=0.1$.}
		\label{tab:SH-space}
	\end{table}
	
	\begin{table}[htbp]
		\centering
		\begin{tabular}{|c|c|c|c|c|c|c|c|c|}
			\hline
			$\tau$ & $H$ & $h$
			& $E_\omega^{\mathrm{Newton}}$ & Order & $\mathrm{CPU}_{\mathrm{Newton}}$
			& $E_\omega^{\mathrm{TG}}$ & Order & $\mathrm{CPU}_{\mathrm{TG}}$\\
			\hline
			$2^{-2}$ & $2^{-1}$ & $2^{-2}$
			& 8.324787 & --- & 0.038
			& 8.323964 & --- & 0.016\\
			\hline
			$2^{-4}$ & $2^{-2}$ & $2^{-4}$
			& 0.814648 & 1.68 & 2.504
			& 0.808762 & 1.68 & 0.436\\
			\hline
			$2^{-6}$ & $2^{-3}$ & $2^{-6}$
			& 0.048539 & 2.03 & 196.691
			& 0.045367 & 2.08 & 21.922\\
			\hline
			$2^{-8}$ & $2^{-4}$ & $2^{-8}$
			& 0.002043 & 2.29 & 31178.4
			& 0.001598 & 2.41 & 1450.68\\
			\hline
		\end{tabular}
		\caption{$L^2$ errors, convergence rates, and CPU times (in seconds) for $\omega_h^n$ at $T=1$ with $\tau=h=H^2$ and $\epsilon=0.1$.}
		\label{tab:SH-omega}
	\end{table}
	
	From Table~\ref{tab:SH-space}, we observe that the errors of both methods decrease as the mesh sizes and time step are refined. The convergence rates of the standard Newton method approach $2.10$, while those of the two-grid method approach $2.14$. Thus, both methods achieve approximately second-order convergence, which agrees with the theoretical error estimates.
	
	Similarly, Table~\ref{tab:SH-omega} shows that the errors for $\omega_h^n$ decrease as the mesh is refined. The convergence rates of the standard Newton method increase from $1.68$ to $2.29$, while those of the two-grid method increase from $1.68$ to $2.41$. These results indicate approximately second-order convergence for $\omega_h^n$ in the discrete maximum-in-time $L^2(\Omega)$ norm. Although we have not derived an error estimate for $\omega_h^n$, the numerical results show that the proposed two-grid method also provides accurate approximations of the auxiliary variable, with errors comparable to those of the standard Newton method.
	
	Moreover, the two-grid method achieves comparable accuracy for both $u_h^n$ and $\omega_h^n$ while requiring significantly less computational cost. Since both variables are computed simultaneously, the CPU times reported in Tables~\ref{tab:SH-space} and \ref{tab:SH-omega} are the same. When $h=2^{-6}$, the CPU time decreases from $196.691$ seconds to $21.922$ seconds, corresponding to a speedup of approximately $9$. On the finest mesh with $h=2^{-8}$, the CPU time decreases from $31178.4$ seconds to $1450.68$ seconds, corresponding to a speedup of approximately $21.5$, or a reduction of $95.3\%$. These results demonstrate that the proposed two-grid method significantly improves computational efficiency while maintaining comparable accuracy for both variables.

	\subsection{Comparison of numerical and exact solutions}
	
	We next compare the two-grid numerical solutions with the exact solutions at different times. We choose $\epsilon=0.1$ and $\tau=h=H^2=2^{-6}$. Figure~\ref{fig:TG_exact_comparison} presents the numerical and exact solutions at $t=0.5,1,1.5$, and $2$.
	
	\newcommand{\SHfigwidth}{0.48\textwidth}
	\newcommand{\SHfigheight}{0.185\textheight}
	\newcommand{\SHfigspace}{3pt}
	
	\begin{figure}[!htbp]
		\centering
		
		\begin{minipage}[t]{\SHfigwidth}
			\centering
			\includegraphics[width=\linewidth,height=\SHfigheight,keepaspectratio]
			{\detokenize{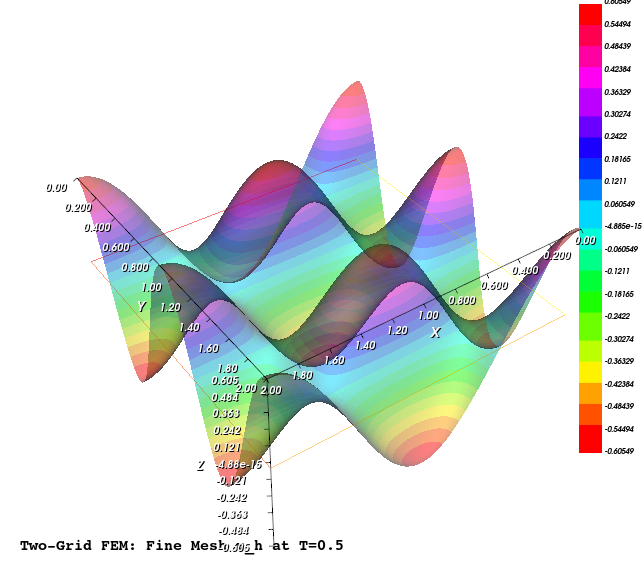}}
			\par\smallskip
			{\small (a) Two-grid solution at $t=0.5$.}
		\end{minipage}
		\hfill
		\begin{minipage}[t]{\SHfigwidth}
			\centering
			\includegraphics[width=\linewidth,height=\SHfigheight,keepaspectratio]
			{\detokenize{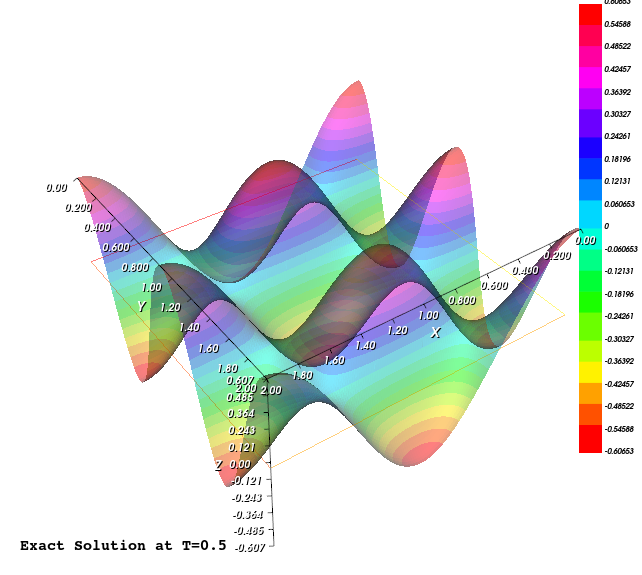}}
			\par\smallskip
			{\small (b) Exact solution at $t=0.5$.}
		\end{minipage}
		
		\vspace{\SHfigspace}
		
		\begin{minipage}[t]{\SHfigwidth}
			\centering
			\includegraphics[width=\linewidth,height=\SHfigheight,keepaspectratio]
			{\detokenize{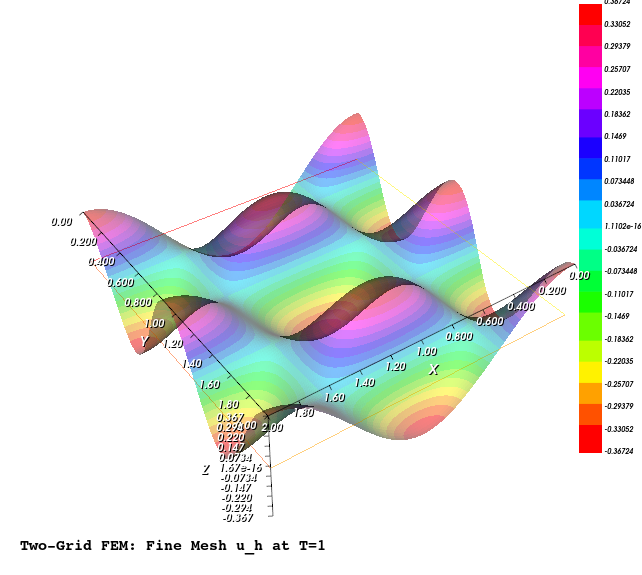}}
			\par\smallskip
			{\small (c) Two-grid solution at $t=1$.}
		\end{minipage}
		\hfill
		\begin{minipage}[t]{\SHfigwidth}
			\centering
			\includegraphics[width=\linewidth,height=\SHfigheight,keepaspectratio]
			{\detokenize{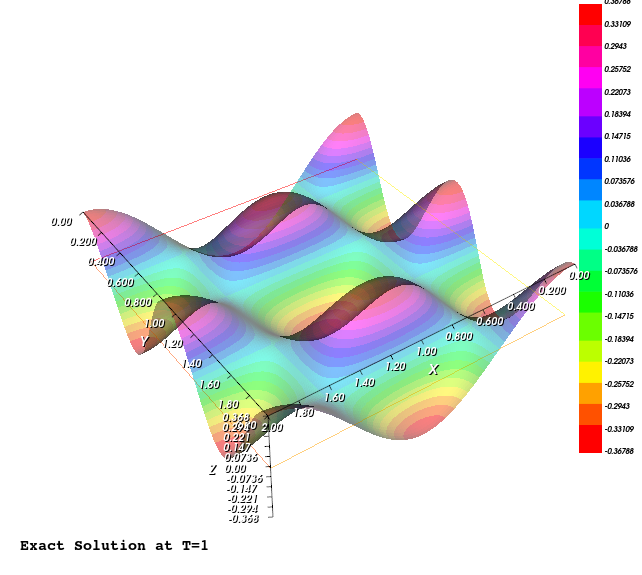}}
			\par\smallskip
			{\small (d) Exact solution at $t=1$.}
		\end{minipage}
		
		\vspace{\SHfigspace}
		
		\begin{minipage}[t]{\SHfigwidth}
			\centering
			\includegraphics[width=\linewidth,height=\SHfigheight,keepaspectratio]
			{\detokenize{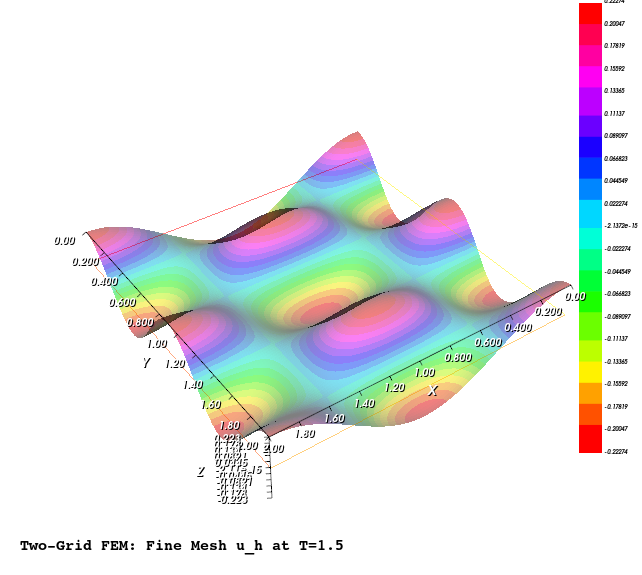}}
			\par\smallskip
			{\small (e) Two-grid solution at $t=1.5$.}
		\end{minipage}
		\hfill
		\begin{minipage}[t]{\SHfigwidth}
			\centering
			\includegraphics[width=\linewidth,height=\SHfigheight,keepaspectratio]
			{\detokenize{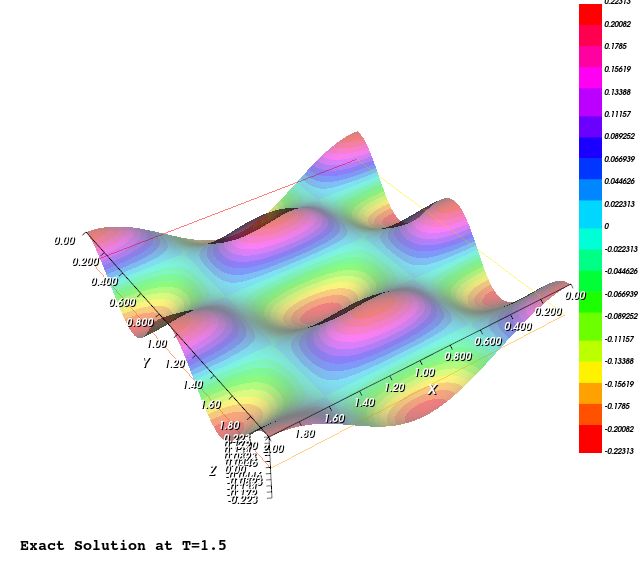}}
			\par\smallskip
			{\small (f) Exact solution at $t=1.5$.}
		\end{minipage}
		
		\vspace{\SHfigspace}
		
		\begin{minipage}[t]{\SHfigwidth}
			\centering
			\includegraphics[width=\linewidth,height=\SHfigheight,keepaspectratio]
			{\detokenize{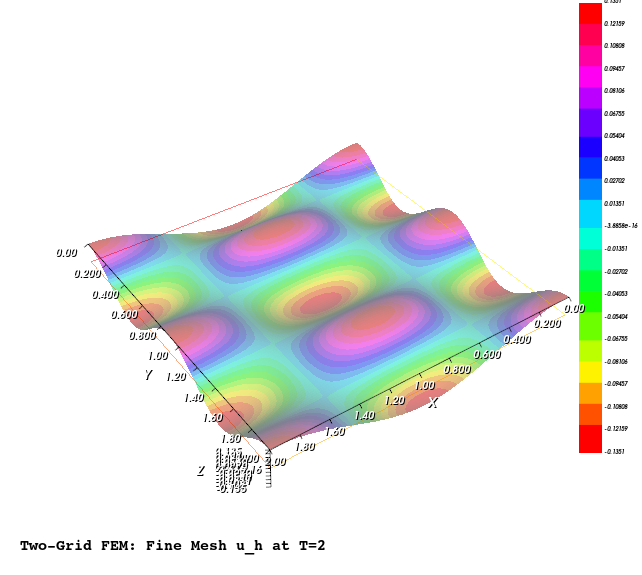}}
			\par\smallskip
			{\small (g) Two-grid solution at $t=2$.}
		\end{minipage}
		\hfill
		\begin{minipage}[t]{\SHfigwidth}
			\centering
			\includegraphics[width=\linewidth,height=\SHfigheight,keepaspectratio]
			{\detokenize{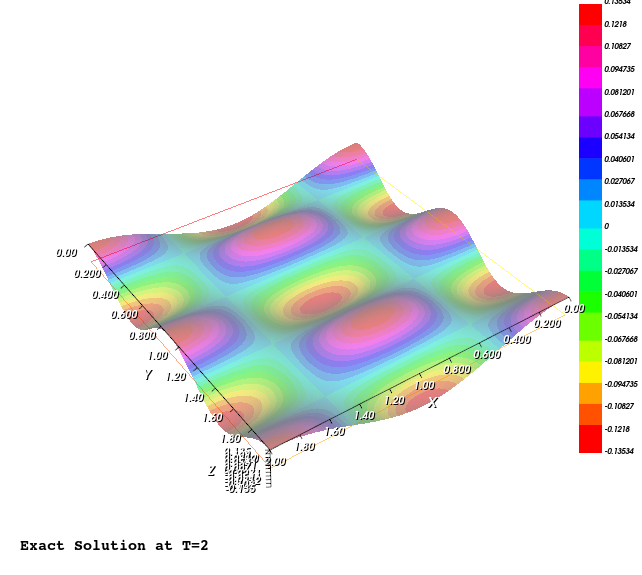}}
			\par\smallskip
			{\small (h) Exact solution at $t=2$.}
		\end{minipage}
		
		\caption{Comparison of the two-grid numerical solutions and exact solutions at $t=0.5,1,1.5$, and $2$ with $\epsilon=0.1$ and $\tau=h=H^2=2^{-6}$.}
		\label{fig:TG_exact_comparison}
	\end{figure}
	
	From Figure~\ref{fig:TG_exact_comparison}, we observe that the two-grid numerical solutions agree well with the exact solutions at different times. In particular, the numerical solutions accurately capture the spatial patterns and the decay of the solution amplitude. These results further confirm the accuracy of the proposed two-grid method.

	\section*{Declarations of Funding}\,
	
	The authors Quan Bui and Liet Vo were supported by the National Science Foundation (NSF) under Grant No. DMS-2530211.
	
	\section*{Data Availability} \,
	
	Data sharing is not applicable to this article as no datasets were generated or analysed during the current study.
	
	\section*{Declaration of Conflict of Interest}\,
	
	The authors have no conflict of interest.

	\bibliographystyle{abbrv}
	\bibliography{references}

\end{document}